\documentclass[10pt, reqno]{amsart}
\usepackage{graphicx, amssymb, amsmath, amsthm, hyperref, dsfont, cite, color}

\numberwithin{equation}{section}

\let\Re=\undefined\DeclareMathOperator*{\Re}{Re}

\newcommand{\R}{\mathbb{R}}
\newcommand{\C}{\mathbb{C}}

\newcommand{\eps}{\varepsilon}

\renewcommand{\S}{\mathcal{S}}

\newtheorem{theorem}{Theorem}[section]

\newtheorem*{theorem*}{Theorem}

\newtheorem{proposition}[theorem]{Proposition}

\theoremstyle{definition}
\newtheorem{definition}[theorem]{Definition}

\theoremstyle{remark}

\newcommand{\qtq}[1]{\quad\text{#1}\quad}

\begin{document}

\title[Nonlocal recovery]{Determination of non-radial nonlocal nonlinearities from the scattering map}

\author[L. Campos]{Luccas Campos}
\address{Department of Mathematics, Universidade Federal de Minas Gerais}
\email{luccasccampos@gmail.com}

\author[R. Killip]{Rowan Killip}
\address{CEREMADE, CNRS, Universit\'e Paris Dauphine--PSL, Place du Mar\'echal de Lattre de Tassigny, 75016 Paris, France}
\email{killip@ceremade.dauphine.fr}

\author[J. Murphy]{Jason Murphy}
\address{Department of Mathematics, University of Oregon}
\email{jamu@uoregon.edu}

\author[M. Vi\c{s}an]{Monica Vi\c{s}an}
\address{Institute of Science and Technology Austria (ISTA), Am Campus 1, 3400 Klosterneuburg, Austria}
\email{monica.visan@ist.ac.at}

\maketitle

\begin{abstract}
We show that the small-data scattering map uniquely determines the nonlinearity for Schr\"odinger equations with Hartree-type nonlinearities, removing the radial restriction from our previous work.  Our assumptions on the convolution kernel require only a mild decay condition at infinity and permit a locally integrable singularity at the origin.   
\end{abstract}

\section{Introduction}

We consider Schr\"odinger equations with nonlocal Hartree-type nonlinearities:
\begin{equation}\label{nls}
(i\partial_t + \Delta) u = [K\ast |u|^2]u
\end{equation}
on $\R_t\times\R_x^d$, with $d\geq 3$. As in our previous work \cite{CKMV}, we consider convolution kernels satisfying the following admissibility condition:

\begin{definition}[Admissible kernels]\label{D:admissible} Let $d\geq 3$.  A function $K:\R^d\backslash\{0\}\to\R$ is \emph{admissible with parameter $c\in[2,d)$} if $K$ is measurable and there exists $C>0$ such that
\begin{equation}\label{Kbds}
|K(x)| \leq C\bigl(|x|^{-2}+|x|^{-c}\bigr)\qtq{for a.e.}x\in\R^d\backslash\{0\}.
\end{equation}
\end{definition}
We note that if $K$ is admissible with parameter $c\geq 2$, then $K$ is also admissible with parameter $c'$ for any $c<c'<d$.

By comparing \eqref{nls} with the Hartree equation
\[
(i\partial_t+\Delta) u = [|x|^{-a}\ast |u|^2]u,
\]
we can interpret the bounds in Definition~\ref{D:admissible} as restricting the scaling-critical regularity of \eqref{nls} to $s\in[0,\tfrac{c}{2}-1]$, with the restriction $c<d$ guaranteeing local integrability of the convolution kernel.

As was shown in \cite{CKMV}, \eqref{nls} with an admissible kernel admits a small-data scattering theory in Sobolev spaces; see Theorem~\ref{T:scatter}.  In particular, we may define the scattering map $\mathcal{S}$ on a small ball in $H^{\frac{c}{2}-1}(\R^d)$, which maps an incoming wave $u_-$ at $t=-\infty$ to its scattered state $u_+$ at $t=+\infty$; see \eqref{u_pm} and Definition~\ref{D:scatter}.  The main result of \cite{CKMV} established that for \emph{radial} admissible kernels $K$, the small-data scattering map uniquely determines $K$.  In this work, we show that this result holds in the general (non-radial) setting.

\begin{theorem}\label{T} Let $K_1,K_2$ be admissible in the sense of Definition~\ref{D:admissible} with parameters $2\leq c_1\leq c_2<d$. Let $\S_1,\S_2$ be the corresponding scattering maps, defined on a sufficiently small ball $\mathcal{B}\subset H^{\frac{c_2}{2}-1}(\R^d)$.  

If $\S_1|_{\mathcal{B}} \equiv \S_2|_{\mathcal{B}}$, then $K_1=K_2$ almost everywhere.
\end{theorem}

The determination of an unknown nonlinearity from scattering data has been a topic of renewed interest in recent years.  Early work on such problems generally relied on strong structural assumptions on the nonlinearity; see e.g. \cite{CarlesGallagher, EW, MorStr, PauStr, Sasaki2, Sasaki3, Sasaki, Strauss, Watanabe0, Watanabe, Weder0, Weder1, Weder6, Weder3, Weder5, Murphy, SasakiWatanabe, Sasaki4}. More recent work has treated significantly more general local nonlinearities and also addressed related problems, such as stability and recovery from modified scattering behavior \cite{ChenMurphy1, ChenMurphy2, ChenMurphy3, KMV, KMV2, SBUW, HKV}. 

In our work \cite{CKMV}, we considered \emph{radial} kernels satisfying the admissibility condition of Definition~\ref{D:admissible}, which constitutes a far more general class of nonlocal nonlinearities than had been considered in previous works.  For example, while works such as \cite{Sasaki3} require analyticity of the Fourier transform of the kernel, our notion of admissibility requires only a mild decay condition at infinity and permits a locally integrable singularity at the origin.  The contribution of the present work is to remove the radial restriction in the main result of \cite{CKMV}.

Like many of the works referenced above, including our previous work \cite{CKMV}, our approach relies fundamentally on the \emph{Born approximation} to the scattering map. This entails replacing the full solution with the first Picard iterate in the implicit formula for the scattering map; see Section~\ref{S:Born}. Taking an incoming wave $u_-$ of the form $\eps\varphi$, the leading (cubic) term in the Born approximation shows that the scattering map determines integrals of the form
\begin{equation}\label{intro-Born}
\iint_{\R\times\R^d} [(K\ast |e^{it\Delta}\varphi|^2)e^{it\Delta}\varphi]\overline{e^{it\Delta}\chi}\,dx\,dt
\end{equation}
for Schwartz functions $\varphi$, which represents the incoming wave $u_-$, and $\chi$, which describes a measurement made on the outgoing wave $u_+$.  

In \cite{CKMV}, we built on the techniques appearing in works on local nonlinearities such as \cite{KMV, KMV2, Murphy, ChenMurphy1, ChenMurphy2, ChenMurphy3} and applied the Born approximation with rescaled Gaussian inputs. Concretely, using
\[
\varphi(x)=\chi(x) = \psi(\tfrac{x}{\sigma}),\qtq{where}\psi(x):=\exp\{-\tfrac{|x|^2}{4}\},
\]
we showed that the integrals \eqref{intro-Born} determine the Gaussian averages $\langle |\nabla|^{-1} K,\psi(\tfrac{\cdot}{\sigma})\rangle.$ For \emph{radial} $K$, a Laplace transform argument guarantees that such averages determine $|\nabla|^{-1}K$ and hence $K$ itself. 

As a first approach toward Theorem~\ref{T}, we considered incoming waves $u_-$ that focus (near time zero) at two distinct spatial points with the idea that this should provide a (somewhat blurred) measure of $K(x)$, where $x$ represents the vector separating the two foci.  However, it turns out that this approach does not lead to a simple effective recovery procedure because unwanted interactions between the two wave packets before and after focusing contribute equally to the final measurement.

To remedy this problem, we will employ an incoming wave $\varphi(x)=f(x)+zg(x)$ comprised of a standard radial Gaussian wave packet $f(x)$ that focuses at the origin and a second Gaussian wave packet $g(x)$ that focuses off-center and is subjected to a Galilei boost.  This boost suppresses the unwanted interactions, as the wave packets are now very far apart during the period in which they are not well focused.  However, this motion also means that the final measurement does not simply reveal $K$ at a single point, but rather integrated along the line of relative motion between the two wave packets.  That is, it expresses the X-ray transform of $K$.  This scenario is reminiscent of works such as \cite{EW, Watanabe, Murphy} on linear and (local) nonlinear inverse scattering for Schr\"odinger equations.  It is also a happy outcome!  Inversion of the X-ray transform is a well-developed subject; in particular, we will take advantage of the uniqueness results of Rubin (see Theorem~\ref{T:X}).  

Our incoming wave $\varphi=f+zg$ also has an additional parameter $z\in\C$ that modifies the relative amplitude and phase of the two wave packets $f$ and $g$. Choosing $\chi=g$, this results in an interaction integral \eqref{intro-Born} that is a cubic polynomial in $(z,\bar z)$, from which we may extract the coefficient of $z$.  This coefficient is given by the sum of two functionals applied to $(f,g)$, namely,
\[
\mathcal{J}_{K,1}(f,g):=\iiint \!K(x-y) |e^{it\Delta}f(y)|^2 |e^{it\Delta}g(x)|^2\,dx\,dy\,dt,
\]
which is the term our narrative has focused on, and  
\[
\mathcal{J}_{K,2}(f,g):= \iiint \!K(x-y) [ \overline{e^{it\Delta}f(y)}][e^{it\Delta}g(y)][e^{it\Delta}f(x)][\overline{e^{it\Delta} g(x)}]\,dx\,dy\,dt,
\]
which constitutes the unwanted interactions discussed earlier.

To explain the analysis further, we need the precise forms of the two wave packets:
\[
f_\sigma(x) = \psi(\tfrac{x}{\sigma}) \qtq{and} g_{\sigma,x_0,\xi}(x) = e^{i\sigma^{-2}\xi\cdot x}\psi(\tfrac{x-x_0}{\sigma}).
\]
Here $\sigma>0$ represents the characteristic width of the wave packets, which will be sent to zero.  The wave packet $g$ is centered at the point $x_0\in\R^d$ and travels in the direction $\xi\in\mathbb{S}^{d-1}$.  We will only consider pairs satisfying $x_0\cdot\xi=0$; this suffices to parameterize all lines in $\R^d$.

In Proposition~\ref{P:X}, we establish that
\[
\mathcal{J}_{K,1}(f_\sigma,g_{\sigma,x_0,\xi}) = C\sigma^{2d+2}\bigl( [\mathcal{X}K](x_0,\xi) + o(1) \bigr) \qtq{as}\sigma\to 0,
\]
where $\mathcal{X}$ denotes the X-ray transform \eqref{Xray}, while in Proposition~\ref{P:error}, we show
\[
\mathcal{J}_{K,2}(f_\sigma,g_{\sigma,x_0,\xi})=o(\sigma^{2d+2})\qtq{as}\sigma\to 0. 
\]
In fact, we will see that the contribution of $\mathcal{J}_{K,2}$ is exponentially suppressed as $\sigma\to 0$, which adds to our faith in the practicality of the method we describe. 

In this way, we see that the scattering map determines the X-ray transform of $K$, so that Theorem~\ref{T} may be deduced from the injectivity of the X-ray transform described in Theorem~\ref{T:X}.

The details of the argument are organized as follows: In Section~\ref{S:prelim}, we introduce some notation and collect useful preliminary results, including the small-data scattering theory and Born approximation.  In Section~\ref{S:Reductions}, we carry out two reductions: First, we reduce the scattering map to consideration of the integrals \eqref{intro-Born} introduced above. Second, we reduce the integrals \eqref{intro-Born} to the consideration of the functionals $\mathcal{J}_{K,1}$ and $\mathcal{J}_{K,2}$.  In Section~\ref{S:Compute}, we evaluate these functionals on rescaled and boosted Gaussian inputs, obtaining the X-ray transform as described above.  Finally, in Section~\ref{S:proof}, we prove the main result, Theorem~\ref{T}.

\subsection*{Acknowledgements}  L. C. was partially supported by Conselho Nacional de Desenvolvimento Cient\'ifico e Tecnol\'ogico CNPq grants 307733/2023-8 and 404800/2024-6, Funda\c{c}\~ao de Amparo à Pesquisa do Estado de Minas Gerais - FAPEMIG grants APQ-03186-24 and APQ-03752-25, and CAPES/COFE\-CUB grant 88887.879175/2023-00. Some of this work was completed while R.~K. was visiting the Mathematics Department at UCLA; he is grateful for their hospitality. R.~K. was supported by NSF grant DMS-2452346 and the project ANR-25-CFFS-0004 of the France 2030 program.  M.~V. was supported in part by NSF grant DMS-2348018.

%%%%%%%%%%%%%%%%%%%%%%%%%%%%%%%%%%%%%%%%%%%%%%%%%%%%%%%%%%%%%%%%%%%%%%%%%%%%%%%
\section{Preliminaries}\label{S:prelim}
%%%%%%%%%%%%%%%%%%%%%%%%%%%%%%%%%%%%%%%%%%%%%%%%%%%%%%%%%%%%%%%%%%%%%%%%%%%%%%%

We write $A\lesssim B$ to denote $A\leq CB$ for some $C>0$.  The notation $A\lesssim_a B$ indicates that $A\leq CB$ for some $C=C(a)>0$.  We write $\langle f,g\rangle=\int f\bar g$ for the standard $L^2$ inner product. 

We will need some identities concerning the linear Schr\"odinger propagator $U(t):=e^{it\Delta}$.  To keep formulas within the margins, we introduce the following notation:
\[
[D_\sigma f](x) = f(\tfrac{x}{\sigma}),\quad [T_{x_0}f](x) = f(x-x_0),\quad [M_\xi(t)f](x) = e^{ix\cdot\xi-it|\xi|^2} f(x). 
\]
Throughout the paper, we let
\begin{equation}\label{gaussian}
\psi(x) = \exp\{-\tfrac{|x|^2}{4}\},\qtq{so that} e^{it\Delta}\psi(x) = (1+it)^{-\frac{d}{2}} \exp\{-\tfrac{|x|^2}{4(1+it)}\}.
\end{equation}

We observe that for $x_0,\xi\in\R^d$ and $\sigma>0$, we have
\begin{equation}\label{linear-solutions}
\begin{aligned}
&U(t) D_\sigma \psi = D_\sigma U(\sigma^{-2}t)\psi, \\
& U(t) M_{\sigma^{-2}\xi}(0) T_{x_0} D_\sigma \psi = D_\sigma M_{\sigma^{-1}\xi}(\sigma^{-2} t)U(\sigma^{-2}t) T_{\sigma^{-1}[2\sigma^{-2}t\xi + x_0]} \psi. 
\end{aligned}
\end{equation}

We will make use of the standard Gaussian integral 
\begin{equation}\label{Gaussian-integral}
\int_{\R^d} e^{-\alpha|x|^2}\,dx = (\tfrac{\pi}{\alpha})^{\frac{d}{2}},\quad \Re \alpha>0.
\end{equation}

\subsection{Small-data scattering and the Born approximation}\label{S:Born}

In our previous work \cite{CKMV}, we established small-data scattering for \eqref{nls} with admissible kernels.  The proof follows from a contraction mapping argument, utilizing the standard Strichartz estimates for the free Schr\"odinger equation. 

\begin{theorem}[Small data scattering, \cite{CKMV}]\label{T:scatter} Let $d\geq 3$ and let $K$ be admissible in the sense of Definition~\ref{D:admissible} with parameter $c\in[2,d)$.  Define
\begin{equation}\label{B_eta}
\mathcal{B}_\eta=\{f\in H^{s_c}(\R^d): \|f\|_{H^{s_c}(\R^d)}<\eta\},\qtq{where} s_c:=\tfrac{c}{2}-1.
\end{equation}
There exists $\eta>0$ sufficiently small so that for any $u_-\in \mathcal{B}_\eta$, there is a unique solution $u:\R\times\R^d\to\C$ to \eqref{nls} and a unique $u_+\in H^{s_c}(\R^d)$ such that
\[
\| |\nabla|^\ell u \|_{L_t^4 L_x^{\frac{2d}{d-1}}(\R\times\R^d)} \lesssim \|u_-\|_{\dot H^\ell(\R^d)}\qtq{for}\ell\in\{0,s_c\}
\]
and
\begin{equation}\label{u_pm}
\lim_{t\to\pm\infty}\|u(t)-e^{it\Delta} u_\pm \|_{H^{s_c}(\R^d)} = 0. 
\end{equation}
\end{theorem}

\begin{definition}\label{D:scatter} Given an admissible kernel $K$ with parameter $c\in[2,d)$, we may use Theorem~\ref{T:scatter} to define the \emph{scattering map} $\S:\mathcal{B}_\eta\to H^{s_c}(\R^d)$ by $\S(u_-)=u_+$. 
\end{definition}

Beginning with the Duhamel formula
\[
u(t) = e^{it\Delta} u_- -i\int_{-\infty}^t e^{i(t-s)\Delta} [K\ast |u(s)|^2]u(s)\,ds
\]
for \eqref{nls}, one can derive the following implicit formula for the scattering map:
\begin{equation}\label{implicit}
\mathcal{S}u_- = u_- - i\int_\R e^{-it\Delta}[(K\ast |u(t)|^2)u(t)]\,dt,
\end{equation}
where $u$ is the solution to \eqref{nls} such that $e^{-it\Delta}u(t)\to u_-$ as $t\to-\infty$.  

The following Born approximation, in which one approximates $u(t)$ by the free solution $e^{it\Delta}u_-$ in the implicit formula \eqref{implicit}, will play a central role in the analysis below.  The proof is essentially a recapitulation of the estimates used to prove small-data scattering.  For details, see \cite[Proposition~3.3]{CKMV}.

\begin{proposition}[Born approximation, \cite{CKMV}]\label{P:Born} Let $K$ be admissible in the sense of Definition~\ref{D:admissible}, with parameter $c\in[2,d)$. Define $s_c=\tfrac{c}{2}-1$ and let $\S:\mathcal{B}_\eta\subset H^{s_c}(\R^d)\to H^{s_c}(\R^d)$ denote the scattering map defined in Definition~\ref{D:scatter}. 

For any $\varphi\in \mathcal{B}_\eta$ and $\chi\in L^2(\R^d)$, 
\begin{align*}
i\langle (\S-I)(\varphi),\chi\rangle & = \iint [(K\ast |e^{it\Delta}\varphi|^2) e^{it\Delta}\varphi]\,\overline{e^{it\Delta}\chi}\,dx\,dt \\
& \qquad \qquad + \mathcal{O}\bigl\{\|\varphi\|_{L^2}\|\chi\|_{L^2}\bigl(\|\varphi\|_{L^2}^4 + \|\varphi\|_{\dot H^{s_c}}^4\bigr)\bigr\}.
\end{align*}
\end{proposition}

%%%%%%%%%%%%%%%%%%%%%%%%%%%%%%%%%%%%%%%%%%%%%%%%%%%%%%%%%%%%%%%%%%%%%%%%%%%%%%%
\subsection{The X-ray transform}

The proof of Theorem~\ref{T} relies on the injectivity of the X-ray transform.  We introduce this operator and the relevant injectivity result here. 

We parametrize lines in $\R^d$ by the set
\begin{equation}\label{D:M}
M:=\{(x_0,\xi)\in \R^d\times\mathbb{S}^{d-1}: x_0\cdot\xi = 0\}.
\end{equation}
Here $\xi\in\mathbb{S}^{d-1}$ represents the direction of the line and $x_0$ is the point on the line closest to the origin.  Equivalently,
\[
(x_0,\xi)\qtq{corresponds to the line}\{x_0+t\xi:t\in\R\}.
\]

The natural measure on the set of lines is defined by
\[
\mu(E) = \int_{\mathbb{S}^{d-1}} \int_{\xi^\perp} \mathds{1}_{E}(x_0,\xi)\,dx_0\,d\xi,
\]
where $dx_0$ represents $(d-1)$-dimensional Lebesgue measure on the hyperplane $\xi^\perp := \{x_0\in\R^d: x_0\cdot\xi =0\}$ and $d\xi$ is surface measure on $\mathbb{S}^{d-1}$.  Up to normalization, this is the unique measure on lines that is invariant under translations and rotations; see \cite{Santalo}.

For $f\in L^1_{\text{loc}}(\R^d)$, the \emph{X-ray transform} of $f$ is the function $\mathcal{X}f$ defined by
\begin{equation}\label{Xray}
[\mathcal{X} f](x_0,\xi) = \int_{\R} f(x_0+s\xi)\,ds
\end{equation}
for all $(x_0,\xi)\in M$ for which this integral converges absolutely.

The X-ray transform is injective for functions satisfying suitable integrability conditions:

\begin{theorem}[Injectivity of the X-ray transform, \cite{Rubin1, Rubin2}]\label{T:X} Let $d\geq 2$.  Suppose $W\in L^1_{\text{loc}}(\R^d)$ satisfies
\begin{equation}\label{integrability-condition}
\int_{\R^d} \frac{|W(x)|}{(1+|x|)^{d-1}}\,dx < \infty.
\end{equation}
If
\[
[\mathcal{X}W](x_0,\xi) = 0 \quad \text{for } \mu\text{ a.e. } (x_0,\xi)\in M,
\]
then $W=0$ almost everywhere. 
\end{theorem}

For details, we refer the reader to \cite[Proposition~2.12]{Rubin2} and the references therein.  To match the formulation in \cite{Rubin2} to the one appearing in Theorem~\ref{T:X} one should choose the parameters $(j,k,n)=(0,1,d)$ in \cite[Proposition~2.12]{Rubin2} and observe that in this case, the Radon transform of \cite{Rubin2} corresponds to the X-ray transform \eqref{Xray}.

%%%%%%%%%%%%%%%%%%%%%%%%%%%%%%%%%%%%%%%%%%%%%%%%%%%%%%%%%%%%%%%%%%%%%%%%%%%%%%%
\section{Two Reductions}\label{S:Reductions}
%%%%%%%%%%%%%%%%%%%%%%%%%%%%%%%%%%%%%%%%%%%%%%%%%%%%%%%%%%%%%%%%%%%%%%%%%%%%%%%

The proof of Theorem~\ref{T} begins with two reductions. First, we show that the scattering map determines the cubic term in the Born approximation.  Note that according to the remark after Definition~\ref{D:admissible}, we may assume without loss of generality that any two admissible kernels have the same admissibility parameter $c\in[2,d)$.

\begin{proposition}\label{P:reduction1} Let $K_1,K_2$ be admissible kernels with parameter $c\in[2,d)$ and define 
\[
W=K_1-K_2.
\]
Let $\mathcal{S}_1,\mathcal{S}_2$ be the corresponding scattering maps, defined on a sufficiently small ball $\mathcal{B}\subset H^{\frac{c}{2}-1}(\R^d)$.  

If $\mathcal{S}_1|_{\mathcal{B}}\equiv \mathcal{S}_2|_{\mathcal{B}}$, then for any $\varphi\in H^{\frac{c}{2}-1}(\R^d)$ and any $\chi\in L^2(\R^d)$, 
\begin{equation}\label{reduce1}
\iint [(W\ast|e^{it\Delta}\varphi|^2)\,e^{it\Delta}\varphi]\ \overline{e^{it\Delta}\chi}\,dx\,dt = 0.
\end{equation}
\end{proposition} 

\begin{proof} Fix $\varphi\in H^{\frac{c}{2}-1}(\R^d)$ and $\chi\in L^2(\R^d)$, and observe that for $\eps>0$ sufficiently small we have $\eps\varphi\in\mathcal{B}$.  Applying the Born approximation (Proposition~\ref{P:Born}), we then have
\begin{align*}
i\langle(\mathcal{S}_j-I)(\eps\varphi),\chi\rangle = \eps^3 \iint [(K_j\ast |e^{it\Delta}\varphi|^2)e^{it\Delta}\varphi]\,\overline{e^{it\Delta}\chi}\,dx\,dt + \mathcal{O}_{\varphi,\chi}(\eps^5).
\end{align*}
Thus if $\mathcal{S}_1|_{\mathcal{B}} \equiv \mathcal{S}_2|_{\mathcal{B}}$, we can divide by $\eps^3$ and take the limit as $\eps\to 0$ to obtain
\[
\iint[K_1\ast |e^{it\Delta}\varphi|^2]e^{it\Delta}\varphi\,\overline{e^{it\Delta}\chi}\,dx\,dt = \iint[K_2\ast |e^{it\Delta}\varphi|^2]e^{it\Delta}\varphi\,\overline{e^{it\Delta}\chi}\,dx\,dt. 
\]
This readily yields claim \eqref{reduce1}.
\end{proof}

We now apply polarization in Proposition~\ref{P:reduction1} to obtain a further reduction.

\begin{proposition}\label{P:reduction2}
Let $K_1,K_2$ be admissible kernels with parameter $c\in[2,d)$ and let 
\[
W=K_1-K_2.
\]
Let $\mathcal{S}_1,\mathcal{S}_2$ be the corresponding scattering maps, defined on a sufficiently small ball $\mathcal{B}\subset H^{\frac{c}{2}-1}(\R^d)$.  

If $\mathcal{S}_1|_{\mathcal{B}}\equiv \mathcal{S}_2|_{\mathcal{B}}$, then for any $f,g\in H^{\frac{c}{2}-1}(\R^d)$,
\[
\mathcal{J}_{W,1}(f,g)+\mathcal{J}_{W,2}(f,g) =0,
\]
where
\begin{align}
\mathcal{J}_{W,1}(f,g) &= \iiint \!W(x-y) |e^{it\Delta}f(y)|^2 |e^{it\Delta}g(x)|^2\,dx\,dy\,dt, \label{J1} \\
\mathcal{J}_{W,2}(f,g) &=  \iiint \!W(x-y) [ \overline{e^{it\Delta}f(y)}][e^{it\Delta}g(y)][e^{it\Delta}f(x)][\overline{e^{it\Delta} g(x)}]\,dx\,dy\,dt.\label{J2}
\end{align}
\end{proposition}

\begin{proof} Fix $f,g\in H^{\frac{c}{2}-1}(\R^d)$.  For any $z\in\C$, we may apply Proposition~\ref{P:reduction1} with $\varphi=f+zg$ and $\chi=g$.  In particular, \eqref{reduce1} implies that
\[
P_{W,f,g}(z,\bar z):=\! \iint [(W\ast |e^{it\Delta}(f+zg)|^2)e^{it\Delta}(f+zg)]\,\overline{e^{it\Delta} g}\,dx\,dt= 0 \qtq{for all} z\in\C.
\]
Observing that $P_{W,f,g}(z,\bar z)$ is a cubic polynomial in $z,\bar z$, it follows that each coefficient in $P_{W,f,g}$ must vanish identically. The result now follows from observing that the coefficient of $z$ in $P_{W,f,g}$ is precisely the expression $\mathcal{J}_{W,1}(f,g)+\mathcal{J}_{W,2}(f,g)$ defined above.
\end{proof}

To prove Theorem~\ref{T}, we will show that for suitable inputs $f,g$, the functional $J_{W,1}$ determines the X-ray transform of $W$, while the functional $J_{W,2}$ can be treated as a perturbation.

%%%%%%%%%%%%%%%%%%%%%%%%%%%%%%%%%%%%%%%%%%%%%%%%%%%%%%%%%%%%%%%%%%%%%%%%%%%%%%%
\section{Calculation of the two functionals}\label{S:Compute}
%%%%%%%%%%%%%%%%%%%%%%%%%%%%%%%%%%%%%%%%%%%%%%%%%%%%%%%%%%%%%%%%%%%%%%%%%%%%%%%

The goal of this section is to explicitly calculate and estimate the functionals $\mathcal{J}_{W,1}$ and $\mathcal{J}_{W,2}$ appearing in Proposition~\ref{P:reduction2} on suitable Gaussian inputs. Throughout this section, we will utilize the notation introduced in Section~\ref{S:prelim}.

\begin{proposition}\label{P:X} Let $W$ be admissible in the sense of Definition~\ref{D:admissible}.  For $x_0,\xi\in\R^d$ and $\sigma>0$, define
\[
f_{\sigma} = D_\sigma\psi\qtq{and} g_{\sigma,x_0,\xi} = M_{\sigma^{-2}\xi}(0)T_{x_0}D_\sigma\psi.
\]
Then for $\mu$ a.e. $(x_0,\xi)\in M$, 
\begin{equation}\label{X-ray-limit}
\lim_{\sigma\to 0} \sigma^{-(2d+2)}\mathcal{J}_{W,1}(f_{\sigma},g_{\sigma,x_0,\xi}) = 2^{d-1}\pi^{d}\mathcal{X}W(x_0,\xi),
\end{equation}
where $\mathcal{J}_{W,1}$ is as in \eqref{J1}.
\end{proposition}

\begin{proof} Using \eqref{linear-solutions} and \eqref{Gaussian-integral}, we compute
\begin{align}
\iiint & W(x-y) |e^{it\Delta}f_\sigma(y)|^2 |e^{it\Delta} g_{\sigma,x_0,\xi}(x)|^2 \,dx\,dy\,dt \nonumber \\
&= \sigma^{2d+2} \iiint W(\sigma (x-y)) |e^{it\Delta} \psi(y)|^2 |e^{it\Delta}\psi(x-\sigma^{-1}(2t\xi+x_0))|^2\,dx\,dy\,dt \nonumber \\
&= \sigma^{2d+2} \iiint W(\sigma(x-y)+x_0+2t\xi)|e^{it\Delta}\psi(y)|^2 |e^{it\Delta}\psi(x)|^2\,dx\,dy\,dt \nonumber \\
&= \sigma^{2d+2}  \iiint \tfrac{W(\sigma(x-y)+x_0+2t\xi)}{(1+t^2)^d}
	\exp\bigl\{-\tfrac{|x|^2+|y|^2}{2(1+t^2)}\bigr\}\,dx\,dy\,dt \label{before-change}\\
&= 2^{-d}\sigma^{2d+2} \iiint \tfrac{W(\sigma x + x_0+2t\xi)}{(1+t^2)^d}
	\exp\bigl\{-\tfrac{|x|^2+|y|^2}{4(1+t^2)}\bigr\}\,dx\,dy\,dt \label{after-change}\\
&= \pi^{\frac{d}{2}}\sigma^{2d+2}\iint W(\sigma x + x_0+2t\xi)(1+t^2)^{-\frac{d}{2}}
	\exp\bigl\{-\tfrac{|x|^2}{4(1+t^2)}\bigr\}\,dx\,dt \nonumber \\
&= \pi^{\frac{d}{2}}\sigma^{2d+2}\iint W(x)[\sigma^2(1+t^2)]^{-\frac{d}{2}} \exp\bigl\{-\tfrac{|x-(x_0+2t\xi)|^2}{4\sigma^2(1+t^2)}\bigr\}\,dx\,dt \nonumber \\
 &= 2^d \pi^{d}\sigma^{2d+2} \int [W\ast G_{\sigma,t}](x_0+2t\xi)\,dt,\nonumber
\end{align}
where $G_{\sigma,t}$ is the $L^1$-normalized Gaussian
\[
G_{\sigma,t}(x) := [4\pi\sigma^2(1+t^2)]^{-\frac{d}{2}}\exp\bigl\{-\tfrac{|x|^2}{4\sigma^2(1+t^2)}\bigr\}.
\]
To pass from \eqref{before-change} to \eqref{after-change} we changed variables according to $x'=x-y$ and $y'=x+y$ and then dropped the primes.

We now wish to send $\sigma\to0$ and apply the Dominated Convergence Theorem.  As the dominating function, we will choose
\[
t\mapsto W^*(x_0+2t\xi),
\]
where
\begin{align}\label{W*}
W^*(y):= \sup_{\sigma>0} \ \sup_{t\in\R} \ \bigl[ G_{\sigma,t}* |W| \bigr](y)  \lesssim |y|^{-c} + |y|^{-2}.
% \ \int G_{\sigma,t}(x)  \bigl|W(y-x)\bigr| \,dx \lesssim |y|^{-c} + |y|^{-2}.
\end{align}
Note that the two variables $\sigma$ and $t$ act as the single rescaling of the Gaussian with parameter $\rho=\sigma\sqrt{1+t^2}$.  The inequality in \eqref{W*} is then readily proved directly from \eqref{Kbds} or via domination by the Hardy--Littlewood maximal function. Consequently, we have that  $t\mapsto W^*(x_0+2t\xi)\in L^1(\R)$ provided $x_0\neq 0$, which is to say, the line $t\mapsto x_0+2t\xi$ does not pass through the origin.

By the Lebesgue Differentiation Theorem, $[G_{\sigma,t}*W](y)\to W(y)$ as $\sigma\to0$ for almost every $y\in\R^d$.  By the Fubini Theorem, this implies convergence at almost every point of almost every line parallel to a fixed $\xi\in\mathbb{S}^{d-1}$.  Indeed,
\begin{align}\label{Fubi}
|E| = \int_{\xi^\perp}\int_\R \mathds{1}_E(x_0+s\xi)\,ds\, dx_0 = 2\int_{\xi^\perp}\int_\R \mathds{1}_E(x_0+2t\xi)\,dt\, dx_0
\end{align}
for any $\xi\in\mathbb{S}^{d-1}$ and any measurable $E\subset\R^d$. Applying \eqref{Fubi} with $E$ equal to the complement of the Lebesgue set of $W$, we deduce that for $\mu$-a.e. $(x_0,\xi)\in M$,
\begin{align*}
[W\ast G_{\sigma,t}](x_0+2t\xi)\to W(x_0+2t\xi) \quad\text{for a.e. $t\in\R$}.
\end{align*}
In this way, \eqref{X-ray-limit} follows from the Dominated Convergence Theorem.  Note that matching \eqref{Xray} requires the change of variables $s=2t$, just as in \eqref{Fubi}.
\end{proof}

\begin{proposition}\label{P:error} Let $W$ be admissible in the sense of Definition~\ref{D:admissible}.  For $x_0,\xi\in\R^d$ and $\sigma>0$, let
\[
f_{\sigma} = D_\sigma\psi\qtq{and} g_{\sigma,x_0,\xi} = M_{\sigma^{-2}\xi}(0)T_{x_0}D_\sigma\psi.
\]
Then for $(x_0,\xi)\in M$ with $x_0\neq 0$, 
\begin{equation}\label{vanishing}
\lim_{\sigma\to 0}\, \sigma^{-(2d+2)}\mathcal{J}_{W,2}(f_{\sigma},g_{\sigma,x_0,\xi}) = 0.
\end{equation}
\end{proposition}

\begin{proof} Let us introduce the notation
\[
z_\sigma=z_\sigma(t)=\sigma^{-1}(2t\xi + x_0). 
\]
Using \eqref{linear-solutions} and denoting $\Psi(t,x) = e^{it\Delta}\psi(x)$, we begin by writing
\begin{align*}
&\!\!\!\mathcal{J}_{W,2}(f_{\sigma},g_{\sigma,x_0,\xi}) \\
&=\iiint  W(x-y) [ \overline{e^{it\Delta}f_\sigma(y)}][e^{it\Delta}g_{\sigma,x_0,\xi}(y)] \,[e^{it\Delta}f_\sigma(x)]\,[\overline{e^{it\Delta} g_{\sigma,x_0,\xi}(x)}]\,dx\,dy\,dt \\
& = \sigma^{2d+2} \iiint W\bigl(\sigma(x-y)\bigr)e^{-i\sigma^{-1}\xi\cdot(x-y)}\overline{\Psi(t,y)}\Psi(t,y-z_\sigma) \\
& \quad\quad\quad\quad\quad\quad\quad \times\Psi(t,x) \overline{\Psi(t,x-z_\sigma)} \,dx\,dy\,dt \\
& = \sigma^{2d+2} \iiint  \tfrac{1}{(1+t^2)^d} W(\sigma(x-y)) e^{-i\sigma^{-1}\xi\cdot(x-y)} \\
& \quad\quad\quad\quad\quad\quad  \times \exp\bigl\{-\tfrac{|y|^2}{4(1-it)}-\tfrac{|y-z_\sigma|^2}{4(1+it)}\bigr\}
	\exp\bigl\{-\tfrac{|x|^2}{4(1+it)}-\tfrac{|x-z_\sigma|^2}{4(1-it)}\bigr\}\,dx\,dy\,dt. 
\end{align*}
We now change variables via $x'=x-y$ and $y'=x+y-z_\sigma$ and so obtain
\begin{align*}
&\mathcal{J}_{W,2}(f_{\sigma},g_{\sigma,x_0,\xi}) \\
&=2^{-d}\sigma^{2d+2} \iiint \tfrac{W(\sigma x)}{(1+t^2)^d} \exp\bigl\{ -i\sigma^{-1}\xi\cdot x\bigr\}  \\
&\quad\quad\quad\quad\quad\quad \exp\Bigl\{-\tfrac{|x|^2+|y|^2+|z_\sigma|^2 - 2x\cdot z_\sigma}{8(1-it)}
		-\tfrac{|x|^2+|y|^2+|z_\sigma|^2+2x\cdot z_\sigma}{8(1+it)}\Bigr\}\,dx\,dy \,dt  \\
& = 2^{-d}\sigma^{2d+2} \iiint \tfrac{W(\sigma x)}{(1+t^2)^d} %e^{ix\cdot\{\frac{tz_\sigma}{2(1+t^2)}-\sigma^{-1}\xi\}}
	\exp\Bigl\{ ix\cdot\bigl[\tfrac{tz_\sigma}{2(1+t^2)}-\sigma^{-1}\xi\bigr]
		-\tfrac{|x|^2+|y|^2}{4(1+t^2)} -\tfrac{|z_\sigma|^2}{4(1+t^2)}\Bigr\}\,dx\,dy\,dt. 
\end{align*}

For $(x_0,\xi)\in M$, we have that
\[
|z_\sigma(t)|^2 = \sigma^{-2}[4t^2|\xi|^2+|x_0|^2]=\sigma^{-2}[4t^2+|x_0|^2],
\]
so that for $x_0\neq 0$,
\begin{equation}\label{exponential-decay}
\bigl|\exp\bigl\{-\tfrac{|z_\sigma|^2}{4(1+t^2)}\bigr\}\bigr| \leq \exp\bigl\{-\tfrac{C}{\sigma^2}\bigr\} \qtq{uniformly for} t\in\R
\end{equation}
for some $C=C(|x_0|)>0$. Thus, using \eqref{Gaussian-integral} and the fact that $|x|^{-a}\exp\{-|x|^2\}$ is integrable for $0<a<d$, we obtain
\begin{align*}
\bigl|& \mathcal{J}_{W,2}(f_\sigma,g_{\sigma,x_0,\xi})\bigr| \\
& \lesssim \sigma^{2d+2}\exp\{-\tfrac{C}{\sigma^2}\}\sum_{a\in\{2,c\}} \iiint |\sigma x|^{-a} \exp\{-\tfrac{|x|^2}{4(1+t^2)}-\tfrac{|y|^2}{4(1+t^2)}\}(1+t^2)^{-d}\,dx\,dy\,dt \\
& \lesssim \sigma^{2d+2}\exp\{-\tfrac{C}{\sigma^2}\}\sum_{a\in\{2,c\}} \sigma^{-a}\iint |x|^{-a} \exp\{-\tfrac{|x|^2}{4(1+t^2)}\}(1+t^2)^{-\frac{d}{2}}\,dx\,dt \\
& \lesssim \sigma^{2d+2}\exp\{-\tfrac{C}{\sigma^2}\}\sum_{a\in\{2,c\}}\sigma^{-a} \int (1+t^2)^{-\frac{a}{2}}\,dt \\
& \lesssim \sigma^{2d+2-c}\exp\{-\tfrac{C}{\sigma^2}\}
\end{align*}
for $\sigma\in(0,1]$. Thus
\[
\sigma^{-(2d+2)}\bigl| \mathcal{J}_{W,2}(f_\sigma,g_{\sigma,x_0,\xi})\bigr| \lesssim  \sigma^{-c}\exp\{-\tfrac{C}{\sigma^2}\} \to 0 \qtq{as} \sigma\to 0,
\]
completing the proof of \eqref{vanishing}.
\end{proof}

%%%%%%%%%%%%%%%%%%%%%%%%%%%%%%%%%%%%%%%%%%%%%%%%%%%%%%%%%%%%%%%%%%%%%%%%%%%%%%%
\section{Proof of the main result}\label{S:proof}
%%%%%%%%%%%%%%%%%%%%%%%%%%%%%%%%%%%%%%%%%%%%%%%%%%%%%%%%%%%%%%%%%%%%%%%%%%%%%%%

In this section, we complete the proof of  the main result, Theorem~\ref{T}.

Suppose $K_1,K_2$ are admissible kernels.  Without loss of generality, we may assume their admissibility parameters are both equal to $c\in[2,d)$.  The corresponding scattering maps $\mathcal{S}_1,\mathcal{S}_2$ may be defined on a sufficiently small ball $\mathcal{B}\subset H^{\frac{c}{2}-1}(\R^d)$.  We assume that $\mathcal{S}_1|_{\mathcal{B}}\equiv \mathcal{S}_2|_{\mathcal{B}}$. 

We set $W=K_1-K_2$, which we note is also admissible with parameter $c$.  Given $(x_0,\xi)\in M$ and $\sigma>0$ we define
\[
f_{\sigma} = D_\sigma\psi\qtq{and} g_{\sigma,x_0,\xi} = M_{\sigma^{-2}\xi}(0)T_{x_0}D_\sigma\psi.
\]
By Proposition~\ref{P:reduction2}, we have that
\begin{equation}\label{sum-vanishes}
\mathcal{J}_{W,1}(f_\sigma,g_{\sigma,x_0,\xi}) + \mathcal{J}_{W,2}(f_\sigma,g_{\sigma,x_0,\xi})= 0 \qtq{for}\sigma>0\qtq{and} (x_0,\xi)\in M,
\end{equation}
with $\mathcal{J}_{W,1}$ and $\mathcal{J}_{W,2}$ defined as in \eqref{J1}--\eqref{J2}. Combining Proposition~\ref{P:X} and Proposition~\ref{P:error}, multiplying \eqref{sum-vanishes} by $\sigma^{-(2d+2)}$, and taking the limit as $\sigma\to 0$, we obtain
\[
\mathcal{X}W(x_0,\xi) = 0 \quad \text{for $\mu$ a.e. }(x_0,\xi)\in M.
\]
Observing that the admissibility condition guarantees that $W$ satisfies the integrability condition \eqref{integrability-condition}, we may now apply Theorem~\ref{T:X} to conclude that $W=0$ almost everywhere, which implies $K_1=K_2$ almost everywhere.  \qed

%%%%%%%%%%%%%%%%%%%%%%%%%%%%%%%%%%%%%%%%%%%%%%%%%%%%%%%%%%%%%%%%%%%%%%%%%%%%%%%

\end{document}